\documentclass[11pt,a4paper]{article}
\usepackage[T1]{fontenc}
\usepackage{lmodern}
\usepackage[margin=29mm]{geometry}
\usepackage{amsmath,amssymb,amsthm}
\usepackage{microtype}
\usepackage{fancyhdr}
\usepackage{hyperref}
\hypersetup{hidelinks,
  pdftitle={Conformality Is Not Preserved by the Smyth Powerspace Construction},
  pdfauthor={Chong Shen, Xiaoyong Xi, Hailong Xu, Dongsheng Zhao}}
\newtheorem{theorem}{Theorem}[section]
\newtheorem{lemma}[theorem]{Lemma}
\newcommand{\K}{\mathsf{K}}
\newcommand{\Q}{\mathsf{Q}}
\newcommand{\N}{\mathbb{N}}
\newcommand{\Ocal}{\mathcal{O}}
\newcommand{\A}{\mathcal{A}}
\newcommand{\Ucal}{\mathcal{U}}
\newcommand{\boxx}{\square}
\begin{document}
\thispagestyle{plain}
\begin{center}
{\LARGE\bfseries Conformality Is Not Preserved by the\\[3pt]
Smyth Powerspace Construction\par}
\vspace{10pt}
{\large Chong Shen$^{1,2}$, Xiaoyong Xi$^{3,\ast}$, Hailong Xu$^{3}$ and Dongsheng Zhao$^{4}$\par}
\vspace{5pt}
{\small
$^{1}$ School of Science, Beijing University of Posts and Telecommunications,\\
Beijing, 100876, China\\[3pt]
$^{2}$ Key Laboratory of Mathematics and Information Networks (Beijing University of Posts and\\
Telecommunications), Ministry of Education, Beijing, China\\[3pt]
$^{3}$ School of Mathematics and Statistics, Yancheng Teachers University,\\
Yancheng 224002, China\\[3pt]
$^{4}$ Mathematics and Mathematics Education, National Institute of Education,\\
Nanyang Technological University, 1 Nanyang Walk, 637616, Singapore\\[3pt]
$^{\ast}$ Corresponding author: Xiaoyong Xi; \href{mailto:xixy@yctu.edu.cn}{xixy@yctu.edu.cn}\par}
\end{center}
\begin{abstract}
A well-filtered space is called conformal if the upper Vietoris and Scott topologies agree on the poset of its nonempty compact saturated subsets ordered by reverse inclusion. We construct a dcpo whose Scott space is conformal but whose Smyth powerspace is not conformal. The construction combines a bottom-deleted fan with the Smyth powerdomain of a countable metric fan, and adjoins an isolated point. Two complementary finiteness properties yield a Scott-open subset of the second Smyth powerspace that is not upper Vietoris open. The failure of coincidence is witnessed by compact saturated families generated by two elements of the first power.
\end{abstract}

\section{Introduction}
For a $T_0$ space $X$, its Smyth powerspace $\Q X$ is the space of nonempty compact saturated subsets of $X$ equipped with the upper Vietoris topology. The specialization order of $\Q X$ is reverse inclusion, which also induces a Scott topology on the same underlying set. If $X$ is well-filtered, the upper Vietoris topology is contained in the Scott topology. The two topologies agree, for instance, when $\Q X$ is first countable \cite{xu-yang}. We call a well-filtered space with this coincidence property conformal.

The Smyth powerspace construction preserves well-filteredness \cite{xu-xi-zhao}. However, equality of the upper Vietoris and Scott topologies at the first level does not automatically imply equality at the second level. We establish the following counterexample within the class of Scott spaces of dcpos: there exists a dcpo $P$ such that $\Sigma P$ is conformal, but $\Q(\Sigma P)$ is not. The proof exploits two fans whose compact subsets satisfy different finiteness conditions, and detects the discrepancy on two-generated compact saturated families.

\section{Preliminaries}
For a poset $L$, write $\sigma(L)$ for its Scott topology and $\Sigma L$ for its Scott space. A dcpo is a poset in which every nonempty directed subset has a supremum. A Scott-open set is an upper set inaccessible by directed suprema. We write $\uparrow_L x$ for the principal upper set of $x$ in $L$, omitting the subscript when the order is clear. For a $T_0$ space, saturated subsets are precisely the upper sets in the specialization order. Throughout, $\N=\{1,2,\ldots\}$.

Let $\K(X)$ be the poset of nonempty compact saturated subsets of a $T_0$ space $X$, ordered by reverse inclusion. Its upper Vietoris topology has as a base the sets
\[
\boxx U=\{K\in\K(X): K\subseteq U\},\qquad U\in\Ocal(X).
\]
We denote the resulting space by $\Q X$ and put $\Q^2 X=\Q(\Q X)$. In particular, $\uparrow_{\K(X)} K=\{L\in\K(X): L\subseteq K\}$.

A space $X$ is well-filtered if for every nonempty filtered family $(K_i)_{i\in I}$ in $\K(X)$ and every open set $U\subseteq X$,
\[
\bigcap_{i\in I}K_i\subseteq U\quad\Longrightarrow\quad K_i\subseteq U\text{ for some }i\in I.
\]
Here filtered refers to ordinary inclusion. For a well-filtered space, the intersection of such a family is nonempty and compact: nonemptiness follows by taking $U=\emptyset$, and compactness follows by applying well-filteredness to the union of an open cover of the intersection. Hence $\K(X)$ is a dcpo with directed suprema given by intersections, and every open box is Scott open. We say that $X$ is conformal if it is well-filtered and $\Ocal(\Q X)=\sigma(\K(X))$. We use the nonempty-set convention throughout.

We shall use two known facts: if $X$ is well-filtered, then $\Q X$ is well-filtered \cite{xu-xi-zhao}; and if, in addition, $\Q X$ is first countable, then $X$ is conformal \cite{xu-yang}.

\begin{lemma}\label{lem:union}
If $\A$ is a compact subset of $\Q X$, then $\bigcup\A$ is a compact saturated subset of $X$.
\end{lemma}
\begin{proof}
Let $\Ucal$ be an open cover of $\bigcup\A$. The boxes based on finite unions of members of $\Ucal$ cover $\A$, because each $K\in\A$ is compact. A finite subcover of $\A$ by these boxes supplies a finite subcover of $\bigcup\A$ by members of $\Ucal$. The union is saturated because each member is saturated.
\end{proof}

\section{Two conformal Scott spaces}
Let $D$ consist of a greatest element $s$ and points $d_{n,m}$, where $n,m\in\N$. For each $n$, the points $d_{n,m}$ form a strictly increasing chain with supremum $s$. Points on distinct chains are incomparable. Adjoining a bottom element gives the complete lattice $L_{\mathrm{fan}}$ studied in \cite{xu-shen-xi-zhao}. Goubault-Larrecq described its compact saturated sets and proved the coincidence of its two hyperspace topologies \cite{goubault}. We give the argument for the bottom-deleted fan.

Let $M$ consist of a point $q$ and isolated points $t_{n,m}$, where $n,m\in\N$. A neighbourhood base at $q$ is
\[
V_N=\{q\}\cup\{t_{n,m}:n\geq N,\ m\in\N\},\qquad N\in\N.
\]
Put $E=\K(M)$, with the reverse-inclusion order, and write $e=\{q\}$ and $e_{n,m}=\{t_{n,m}\}$. For each $n$, write $R_n=\{t_{n,m}:m\in\N\}$.

\begin{lemma}\label{lem:fans}
The posets $D$ and $E$ are dcpos and their Scott spaces are conformal. Moreover:
\begin{enumerate}
\item Every compact subset of $\Sigma D$ meets only finitely many chains $\{d_{n,m}:m\in\N\}$.
\item For every compact subset $T$ of $\Sigma E$, the set $\bigcup T$ meets each row $R_n$ in a finite set.
\end{enumerate}
\end{lemma}
\begin{proof}
A directed subset of $D$ either contains $s$ or lies in one chain, so $D$ is a dcpo. A nonempty upper set is Scott open exactly when it contains a tail of every chain. A proper Scott-closed set meets each chain in a finite initial segment. If it meets at least two chains, partitioning the chains that it meets into two nonempty parts expresses it as a union of two proper closed subsets. Hence every nonempty irreducible closed set is principal, including $D=\downarrow s$. Thus $\Sigma D$ is sober and, consequently, well-filtered.

Suppose that a compact upper set $K$ meets infinitely many chains. Take the least point of $K$ on each occupied chain, and let $J$ be the set of these points. For $h\in J$ put
\[
O_h=D\setminus\bigcup_{x\in J\setminus\{h\}}\downarrow x.
\]
Each $O_h$ is upper and contains a tail of every chain. The sets $O_h$ cover $K$, and each contains just one point of $J$. This contradicts compactness. Since the saturation of a compact set is compact, the conclusion also holds for compact subsets that are not upper sets.

Let $G$ be Scott open in $\K(\Sigma D)$ and let $K\in G$. Starting with $K_0=K$, choose $m_n$ inductively so that
\[
K_n=K_{n-1}\cup\uparrow d_{n,m_n}\in G.
\]
This is possible because the compact upper sets $K_{n-1}\cup\uparrow d_{n,m}$ decrease to $K_{n-1}$ as $m$ increases; note that $s\in K_{n-1}$. The union $U=\bigcup_{n\geq0}K_n$ contains a tail of every chain and is Scott open. A compact upper set $L\subseteq U$ meets only finitely many chains, and its part on chain $j$ is already contained in $K_j$. Consequently $L\subseteq K_N$ for some $N$. Upperness of $G$ in the reverse-inclusion order yields $K\in\boxx U\subseteq G$. The reverse inclusion of topologies follows from well-filteredness. Thus $\Sigma D$ is conformal.

The space $M$ is second countable and metrizable: assign distance $1/n$ from $t_{n,m}$ to $q$, and assign to two distinct noncentral points the sum of their distances to $q$. Each row $R_n$ is closed and discrete and therefore meets a compact subset of $M$ in a finite set. As $M$ is Hausdorff, it is well-filtered, so $E$ is a dcpo.

If a space has a countable base, the boxes of finite unions of basic open sets form a countable base of its Smyth powerspace, by compactness of its members. Thus both $\Q M$ and $\Q^2 M$ are second countable. Applying the coincidence theorem of Xu and Yang \cite{xu-yang} first to $M$ gives $\Sigma E=\Q M$; applying it to the well-filtered space $\Q M$ \cite{xu-xi-zhao} gives conformality of $\Sigma E$. Finally, for every compact $T\subseteq\Sigma E=\Q M$, Lemma~\ref{lem:union} shows that $\bigcup T$ is compact in $M$, so it meets each $R_n$ in a finite set.
\end{proof}

\section{The counterexample}
Let $Y=D\oplus E$ be the ordinal sum, in which every element of $D$ lies strictly below every element of $E$. Adjoin an incomparable element $b$ and put
\[
P=Y\sqcup\{b\}.
\]
We equip $D$, $E$, $Y$ and $P$ with their Scott topologies and also use the underlying sets to denote the corresponding subspaces. In the following, $\K(P)$ abbreviates $\K(\Sigma P)$, and similarly for the other posets.

\begin{lemma}\label{lem:P}
The poset $P$ is a dcpo and $\Sigma P$ is conformal.
\end{lemma}
\begin{proof}
A directed subset of $Y$ meeting $E$ has a cofinal part in $E$, whereas a directed subset contained in $D$ has its supremum in $D$. Hence $Y$ is a dcpo. Its Scott opens are the opens $V$ of $E$ and the sets $U\cup E$ with $U$ open in $D$. Directed subsets of $P$ lie in a single summand, so $P$ is a dcpo and its Scott space is the topological sum of $\Sigma Y$ and $\{b\}$.

The compact saturated sets of $Y$ are precisely the members of $\K(E)$ and the sets $C\cup E$ with $C\in\K(D)$. Indeed, a saturated set meeting $D$ contains all of $E$. Its intersection with $D$ is compact if the set is compact, since $D$ is closed in $Y$. Conversely, a finite subcover of the nonempty set $C$ already covers $E$, because any open set meeting $C$ contains $E$. Thus
\[
\K(Y)\cong\K(D)\oplus\K(E).
\]
The space $Y$ is well-filtered. If a filtered family in $\K(Y)$ has a member contained in $E$, the members contained in that member are cofinal and well-filteredness of $E$ applies. Otherwise, the intersections with $D$ form a filtered family in $\K(D)$ with nonempty intersection. Any open containing the intersection of the original family must then have the form $U\cup E$, and well-filteredness of $D$ applies to $U$.

Under the above order isomorphism, the box of an open $V\subseteq E$ corresponds to $\boxx V$ in the upper summand, and the box of $U\cup E$ corresponds to $\boxx U$ in the lower summand together with the entire upper summand. By Lemma~\ref{lem:fans}, these sets form a base of the Scott topology of the ordinal sum. Thus $Y$ is conformal.

For a filtered family in $\K(P)$, a member $\{b\}$, if present, is cofinal by itself. If a member omits $b$, there is a cofinal subfamily in $\K(Y)$. In the remaining case all members contain $b$ and meet $Y$, and their intersections with $Y$ form a filtered family in $\K(Y)$. These cases establish well-filteredness of $P$.

Let $G$ be a Scott-open neighbourhood of $A\in\K(P)$. If $A=\{b\}$, take $\boxx\{b\}$. If $A$ omits $b$, pull $G$ back along the inclusion $\K(Y)\to\K(P)$ and use conformality of $Y$ to obtain a box around $A$ inside $G$. If $A$ meets both summands, pull $G$ back along $C\mapsto C\cup\{b\}$. Both maps preserve filtered intersections. There is an open $U\subseteq Y$ containing $A\cap Y$ such that $C\cup\{b\}\in G$ for all $C\in\boxx U$. Upperness of $G$ for reverse inclusion gives $C\in G$ for all such $C$, and also $\{b\}\in G$ since $\{b\}\subseteq A$. Hence $A\in\boxx(U\cup\{b\})\subseteq G$. This proves conformality of $\Sigma P$.
\end{proof}

\begin{theorem}\label{thm:main}
The Scott space $\Sigma P$ is conformal, but its Smyth powerspace $\Q(\Sigma P)$ is not conformal. More precisely,
\[
\Ocal(\Q^2(\Sigma P))\subsetneq\sigma(\K(\Q(\Sigma P))).
\]
\end{theorem}
\begin{proof}
By Lemma~\ref{lem:P}, it remains to separate the second-level topologies. For $z\in D$ and $w\in E$, put
\begin{gather*}
A_z=\uparrow_P z,\qquad B_w=\uparrow_P w\cup\{b\},\\
H(z,w)=\uparrow_{\K(P)} A_z\cup\uparrow_{\K(P)} B_w.
\end{gather*}
The two inner sets belong to $\K(P)$, and the finite union of principal upper sets $H(z,w)$ belongs to $\K(\Q(\Sigma P))$. Define
\begin{align*}
R&=\boxx\bigl(\boxx Y\cup\boxx(E\cup\{b\})\bigr),\\
I(\A)&=\{(n,m): A_{d_{n,m}}\in\A\text{ and }B_{e_{n,m}}\in\A\},\qquad \A\in R,\\
W&=\{\A\in R:I(\A)=\emptyset\}.
\end{align*}
The inner boxes are open in $\Q(\Sigma P)$, and $R$ is upper Vietoris open in its Smyth power. Since $\Q(\Sigma P)$ is well-filtered \cite{xu-xi-zhao}, $R$ is also Scott open. Every $K\in\A\in R$ containing $b$ is contained in $E\cup\{b\}$.

\textbf{Step 1.} The set $I(\A)$ is finite for each $\A\in R$. By Lemma~\ref{lem:union}, $\bigcup\A$ is compact in $P$. As $D$ is closed in $P$, the set $(\bigcup\A)\cap D$ is compact and meets only finitely many chains by Lemma~\ref{lem:fans}. Any $(n,m)\in I(\A)$ contributes $d_{n,m}$ to this intersection, so only finitely many values of $n$ are possible.

Let $\A_b=\{K\in\A:b\in K\}$. Its complement in $\A$ is $\A\cap\boxx Y$, so $\A_b$ is compact. Its union lies in $E\sqcup\{b\}$, where $E$ is relatively closed. Hence
\[
T=\Bigl(\bigcup\A_b\Bigr)\cap E
\]
is compact in $\Sigma E$. If $(n,m)\in I(\A)$, then $e_{n,m}\in T$, so $t_{n,m}\in\bigcup T$. Lemma~\ref{lem:fans} gives only finitely many values of $m$ for each of the finitely many possible $n$. This proves the claim.

\textbf{Step 2.} The set $W$ is Scott open. It is upper for reverse inclusion. Suppose the intersection of a nonempty filtered family $(\A_i)_i$ lies in $W$. Since $R$ is Scott open, some $\A_{i_0}$ belongs to $R$. Pass to the cofinal subfamily contained in $\A_{i_0}$. For every pair in the finite set $I(\A_{i_0})$, at least one of its two defining compact sets is missing from some member of this subfamily, since the intersection has no such pair. Filteredness gives a single member excluding at least one defining set from each pair. No new pair can occur in a subfamily of $\A_{i_0}$. If $I(\A_{i_0})$ is empty, $\A_{i_0}$ itself suffices. Thus some $\A_i$ lies in $W$, proving Scott openness.

\textbf{Step 3.} The set $W$ is not upper Vietoris open. The map $H:\Sigma D\times\Sigma E\to\Q^2(\Sigma P)$ is continuous for the product topology. For an open $U\subseteq P$, the preimage of $\boxx U$ under $z\mapsto A_z$ is $D\cap U$. Under $w\mapsto B_w$ it is $E\cap U$ if $b\in U$, and empty otherwise. For any open $V\subseteq\Q(\Sigma P)$,
\[
H(z,w)\subseteq V\Longleftrightarrow A_z,B_w\in V,
\]
since $V$ is upward closed for reverse inclusion. This proves continuity.

Every $H(z,w)$ belongs to $R$. The set $A_s$ meets $D$ only at $s$, and $B_e$ is disjoint from $D$. Thus $H(s,e)\in W$. On the other hand, each $H(d_{n,m},e_{n,m})$ contains both compact sets defining the pair $(n,m)$, so it lies outside $W$.

Every product neighbourhood of $(s,e)$ contains some $(d_{n,m},e_{n,m})$. Indeed, the singleton map $M\to\Q M=\Sigma E$ is continuous, since the inverse image of $\boxx V$ is $V$. A neighbourhood of $e$ therefore contains all $e_{n,m}$ in every sufficiently late row. Fix such an $n$. A neighbourhood of $s$ contains $d_{n,m}$ for all sufficiently large $m$. Hence $H^{-1}(W)$ is not product open. By continuity of $H$, $W$ is not upper Vietoris open. This gives the asserted strict inclusion and completes the proof.
\end{proof}

\end{document}